\documentclass[11pt,reqno]{amsart}
\usepackage[letterpaper,textwidth=6.32in,textheight=9.00in,centering,headsep=17pt]{geometry}
\usepackage[T1]{fontenc}
\usepackage{lmodern,amsmath,amssymb,booktabs}
\usepackage[expansion=false]{microtype}
\usepackage{xcolor}
\definecolor{linkblue}{RGB}{19,65,99}
\usepackage[colorlinks=true,allcolors=linkblue,bookmarksnumbered=true,hypertexnames=false]{hyperref}
\hypersetup{pdftitle={Joint algebraic independence of Gamma values, prime logarithms, odd zeta and even beta values},pdfauthor={Li Xiang}}
\newtheorem{theorem}{Theorem}[section]
\newtheorem{lemma}[theorem]{Lemma}
\newtheorem{proposition}[theorem]{Proposition}
\newtheorem{corollary}[theorem]{Corollary}
\theoremstyle{definition}
\newtheorem{upstreamresult}[theorem]{Input}
\newtheorem{example}[theorem]{Example}
\newtheorem{definition}[theorem]{Definition}
\theoremstyle{remark}

\numberwithin{equation}{section}
\newcommand{\Q}{\mathbb Q}
\newcommand{\C}{\mathbb C}
\newcommand{\Z}{\mathbb Z}
\newcommand{\N}{\mathbb N}
\newcommand{\Gal}{\operatorname{Gal}}
\newcommand{\trdeg}{\operatorname{trdeg}}

\newcommand{\A}{\mathcal A}
\newcommand{\B}{\mathcal B}

\newcommand{\PP}{\mathcal P}

\newcommand{\tate}{\tau}
\newcommand{\ind}{\mathbf 1}
\newcommand{\lean}[1]{\texttt{\small\detokenize{#1}}}
\newcommand{\pin}{0a7d702ba75db81ba09de7600adeefcd637588c1}
\newcommand{\revision}{1ceb706016af0a764a3441417a2f0d84ed5b5110}
\newcommand{\repo}{https://github.com/lixiang90/FourRows-Lean}
\newcommand{\oai}{https://github.com/openai/math}
\newcommand{\modulelink}[2]{\href{\repo/blob/\revision/#1.lean}{\lean{#2}}}
\newcommand{\up}[2]{\href{\oai/blob/\pin/lean/OAI/NumberTheory/Transcendence/#1.lean}{\lean{#2}}}
\newcommand{\paperlink}[2]{\href{\oai/blob/\pin/preprints/#1-December-11-2026/paper.pdf}{\emph{#2}}}
\newcommand{\coderev}[1]{{\footnotesize\texttt{#1}}}

\title[Joint algebraic independence of special values]{Joint algebraic independence of Gamma values,\\
prime logarithms, odd zeta and even beta values}
\author{Li Xiang}
\date{December 14, 2026}

\begin{document}
\begin{abstract}
We give an explicit set of rational arguments for which the Gamma values,
together with \(\pi\), all prime logarithms, all odd zeta values of weight at
least three and all positive even Dirichlet beta values, are algebraically
independent over the algebraic numbers. For every \(N>2\) the set contains
exactly \(\varphi(N)/2\) arguments of denominator dividing \(N\).
For arbitrary nonintegral rational arguments we obtain an equivalent
finite matrix criterion. We use the CM, period-field and Dirichlet
theorems in the OpenAI Lean library. The arithmetic proof separates
denominators by primitive odd characters and separates the remaining
columns by differences on reduction fibres. The joint theorem and the
criterion are formalized in Lean~4. If \(F\) is the field generated by our family over the algebraic
numbers, an integral reduction shows that adjoining all positive rational
Gamma values gives precisely the quadratic extension \(F(\sqrt{\pi})\).
\end{abstract}
\maketitle

\section{The joint family}\label{sec:intro}

Put \(k=\overline{\Q}\subset\C\). Write \(\log\) for the real logarithm
on positive numbers. In the range used here,
\[
  \zeta(s)=\sum_{m\ge1}m^{-s},\qquad
  \beta(s)=\sum_{m\ge0}\frac{(-1)^m}{(2m+1)^s}\qquad (s>1).
\]
Let \(\mathcal T\) consist of \((\log p)_{p\ \mathrm{prime}}\),
\((\zeta(2j+3))_{j\ge0}\) and \((\beta(2j+2))_{j\ge0}\).
For an indexed family \(x=(x_i)_{i\in I}\) in \(\Q\setminus\Z\), set
\begin{equation}\label{eq:family}
  \A(x)=\bigl(\pi,\ (\Gamma(x_i))_{i\in I},\ \mathcal T\bigr).
\end{equation}
All indices form a disjoint union. Algebraic independence means that
evaluation on this family is injective on the polynomial ring over \(k\)
in the labelled variables. Each polynomial has finite support, with no
bound on its degree or the number of labels it uses.

\begin{theorem}[Explicit family]\label{thm:main}
Let \(\B\) be the set of reduced fractions specified in
Definition~\ref{def:table}. The family \(\A(\B)\) is algebraically
independent over \(k\).
\end{theorem}

The first Gamma arguments include \(1/3,1/4,1/5,2/5\). For example,
no nonzero polynomial over \(k\) vanishes at the tuple
\[
 \bigl(\pi,\log 2,\log 3,\Gamma(1/3),\Gamma(1/4),
       \Gamma(1/5),\Gamma(2/5),\zeta(3),\zeta(5),\beta(2),\beta(4)\bigr).
\]
A restriction on the arguments is necessary. For instance
\(\Gamma(1/2)^2=\pi\), and the reflection formula relates \(x\) to \(1-x\).

Write \(U_N=(\Z/N\Z)^\times\), let \(\{y\}=y-\lfloor y\rfloor\), and
write \(\operatorname{den}(x)\) for the positive reduced denominator.
When \(\operatorname{den}(x)\mid N\), define
\begin{equation}\label{eq:column}
  C_{x,N}(u)=\{u x\}-\tfrac12\quad(u\in U_N).
\end{equation}
An integer lift of \(u\) may be chosen arbitrarily.

\begin{theorem}[Criterion for arbitrary arguments]\label{thm:criterion}
The family \(\A(x)\) is algebraically independent over \(k\) if and only
if for every finite \(J\subset I\) and every \(N>0\) divisible by all
\(\operatorname{den}(x_j)\), \(j\in J\), the matrix
\begin{equation}\label{eq:matrix}
  \bigl(C_{x_j,N}(u)\bigr)_{u\in U_N,\,j\in J}
\end{equation}
has column rank \(|J|\) over \(\Q\). For each \(J\) it suffices to use
the least common denominator.
\end{theorem}

We prove the criterion in Sections~\ref{sec:cm} and~\ref{sec:fields}.
The proof needs two distinct coefficient fields. The prime logarithms
are independent over the pure geometric period field. The Dirichlet
values are independent over the field of periods of \(1\)-motives, which
already contains the logarithms. We place a positive power of each
Gamma value in the intersection. Section~\ref{sec:arithmetic} proves the
rank assertion for the explicit set at all levels simultaneously.

\subsection*{Relation to previous work}
The columns \eqref{eq:column} are the centred fractional-part columns
of the Stickelberger matrix, up to the sign convention for the indexing
of its rows.
Conrad constructed divisor-compatible integral bases for the odd quotient
of the Stickelberger module \cite[Theorems 2.2.14 and 4.2.3, \S4.3]{Conrad}.
We specify the representatives, including the choices at powers of \(2\),
and prove independence directly for this particular choice. The integral
argument in Section~\ref{sec:integral} also treats the passage from
reflection and distribution to a torsion-free image.

Our transcendence inputs are the December 2026 OpenAI development
\cite{OAI,Mon,MT,OZ}. The precise results used below are identified
in the Lean sources. The headline result about odd zeta values
alone would not suffice for the coefficient field needed here.
Goel's work on mixed Tate periods \cite{GoelTate} and on the
Rohrlich--Lang conjecture \cite[Theorem 1.2 and Example 5.3]{Goel}
already gives a general setting for combining rational Gamma values
with mixed Tate periods, including prime logarithms and odd zeta values.
Long and Le Blanc \cite{Long} study relative Schanuel statements and
give a related application to Gamma values at fifths and odd zeta values.
For a path-based argument concerning the zeta and beta rows see
\cite{Twin}. Our aim is to give a directly checkable choice at every denominator, an
exact test for any replacement of the Gamma row, and a single Lean proof
for the indicated numerical family. We make no priority claim for the
general combination of these periods.

\section{A choice at each denominator}\label{sec:table}

\begin{definition}[The table \(\B\)]\label{def:table}
Fix \(d\ge3\). For every exact prime power \(q=p^v\Vert d\) put \(r=q/p\).
In \(U_q\) use representatives between \(1\) and \(q-1\). The following
rules specify positive and negative members of pairs, and possibly
one singleton. The signs denote the two halves of a list of pairs.
\begin{enumerate}
\item If \(q=2\), keep no residue.
\item If \(q\) is an odd prime or \(q=4\), put
\(h=\lfloor(q-1)/2\rfloor\). Keep \(h\) as the singleton.
For \(1\le t<h\), keep \(t\) as positive and \(q-t\) as negative.
\item If \(r>2\), the positive residues are
\begin{equation}\label{eq:positive}
 t+jr,\qquad 0<2t<r,\quad p\nmid t,\quad 0\le j\le p-2 .
\end{equation}
Take their negatives modulo \(q\) as negative residues.
There is no singleton.
\end{enumerate}
A unit \(b\in U_d\) is \emph{oriented} if all its local coordinates are
kept and the first paired coordinate, in increasing order of the primes
\(p\), is positive. When all the coordinates are singletons we instead
require their number to be odd. For each oriented \(b\), with \(0<b<d\),
put \(\min(b,d-b)/d\) in \(\B_d\). Set \(\B_1=\B_2=\varnothing\) and
\[
 \B=\bigcup_{d\ge3}\B_d,\qquad \B[N]=\bigcup_{d\mid N}\B_d .
\]
\end{definition}

An oriented unit and its negative cannot both be oriented. A singleton
has its negative deleted, and with only pairs the first sign changes.
Thus reflection into \((0,1/2)\) never identifies two chosen units.
For every odd prime \(p\) all the fractions \(a/p\), \(1\le a\le(p-1)/2\),
occur. In particular the table is infinite.

\begin{example}\label{ex:table}
The following entries give the numerators \emph{at exact denominator}
\(d\).
\[
\begin{array}{c|cccccccccc}
 d&3&4&5&6&7&8&9&12&15&21\\ \hline
 d\B_d &1&1&1,2&\varnothing&1,2,3&1&1,4&\varnothing&1&1,5
\end{array}
\]
At \(d=12\) the moduli \(4\) and \(3\) supply two singletons and no
pair. At \(d=15\), the coordinate at \(3\) is a singleton, so \(1\)
at \(5\) is allowed while \(2\) at \(5\) would give two singletons.
At \(d=21\), the oriented units are \(1\) and \(16\), and the latter
gives \(5/21\). More generally, for \(d\ge3\),
\begin{equation}\label{eq:one}
  1/d\in\B_d\quad\Longleftrightarrow\quad
  d\not\equiv 2\pmod 4\quad\text{and}\quad d\ne12 .
\end{equation}
Indeed \(1\) is positive or a singleton in every local list except at
\(q=2\), and it is a singleton only at \(3\) and \(4\).
\end{example}

\section{CM labels and the Gamma row}\label{sec:cm}

We specify the transcendence results used from \cite{OAI} as inputs,
with links to the corresponding source files. They are proved declarations
in that development. The proofs here start from those results. In
particular, no inference from independence of functions to independence
of their values is involved.

\subsection{The multiplicative classes}
Let \(\tate=2\pi i\) and write \([z]\) for the class of \(z\ne0\) in
\[
 M=\C^\times/k^\times,
\]
written additively. The group is divisible because complex numbers have
roots, and torsion-free because \(z^n\in k^\times\), \(n>0\), implies
\(z\in k^\times\). Thus \(M\) is a \(\Q\)-vector space. Let \(V\) be
the rational span in \(M\) of \([\tate]\) and the classes of CM
eigenperiods. We use the convention of
\up{Exponential/CM/Data}{CM.Data}. Such a period is a nonzero evaluation
of an algebraic eigenform on a rational period vector for the universal
vector extension of a CM abelian variety. The eigenform transforms
through an embedding of the CM field.

For \(g\in G=\Gal(k/\Q)\) and \(N>0\), let \(u_N(g)\in U_N\) be
determined by the action of \(g\) on the \(N\)-th roots of unity,
\(g(\xi)=\xi^{u_N(g)}\). If \(\operatorname{den}(x)\mid N\), write
\(\langle g x\rangle=\{u_N(g)x\}\). Compatibility of restrictions
makes this independent of \(N\).

\begin{upstreamresult}[CM independence and labels]\label{in:CM}
We use the following consequences of the grading and label theorems of
\cite{OAI}.
\begin{enumerate}
\item If \(z_i\ne0\), \([z_i]\in V\) and the classes \([z_i]\) are
linearly independent over \(\Q\), then the \(z_i\) are algebraically
independent over \(k\).
\item There is an injective \(\Q\)-linear map
\(\lambda:V\longrightarrow\Q^G\) with \(\lambda([\tate])=1\).
For every \(x\in\Q\setminus\Z\), the class \([\Gamma(x)]\) belongs to
\(V\) and
\begin{equation}\label{eq:gammaweight}
 \lambda([\Gamma(x)])(g)=1-\langle g x\rangle .
\end{equation}
\end{enumerate}
\end{upstreamresult}

For the first assertion use \up{Exponential/Fields/EPBasic}{free_cm}
with \up{Proofs/ExponentialPi}{Grading.assembled}. For the second,
restrict the map of \up{Proofs/ExponentialPi}{Labels.assembled} to \(V\)
and use \up{Proofs/ExponentialIndependence}{GammaLabels.assembled}
and \up{Exponential/Fields/EPSpecial}{GammaLabels.label}. Only
injectivity on \(V\) is required. This specifies the common label map,
including its normalization on the Tate class.

\begin{proposition}\label{prop:gamma}
The family \((\pi,(\Gamma(x_i))_{i\in I})\) is algebraically independent
over \(k\) exactly when the matrices in Theorem~\ref{thm:criterion}
have full column rank.
\end{proposition}

\begin{proof}
First fix a finite \(J\subset I\). A rational relation between the
multiplicative classes of a tuple \(z_1,\ldots,z_m\) gives, on clearing
denominators, \(\prod z_i^{a_i}=\alpha\in k^\times\) for integers \(a_i\)
not all zero. Moving the negative powers across yields a polynomial
relation with two distinct monomials. Conversely, independence of
the classes implies algebraic independence by Input~\ref{in:CM}(1). Since
\([\pi]=[\tate]\), the desired test is therefore linear independence of
\(1\) and the functions in \eqref{eq:gammaweight}.

For a common denominator \(N\), restriction from \(G\) to \(U_N\)
is surjective by the cyclotomic Galois isomorphism and extension of
embeddings to an algebraic closure. Pullback thus preserves and detects
all linear relations. On \(U_N\) the labels are
\(\tfrac12-C_{x_j,N}\). Subtracting one half of the constant column and
changing sign leaves the question unchanged. The columns \(C_{x_j,N}\)
are odd under \(u\mapsto -u\), since \(u x_j\) is nonintegral. The
constant function is even and nonzero. Adding a relation to its reflection
therefore kills the coefficient of the constant column, leaving exactly
\eqref{eq:matrix}. This argument also detects the zero column at
\(x=1/2\).

If \(D\mid N\), the reduction \(U_N\to U_D\) is onto. Indeed, at primes
of \(D\) lift units to the required prime powers, and at other primes
choose \(1\), then apply the Chinese remainder theorem. Thus inflation
from the least common denominator preserves rank. Finally any linear
or polynomial relation uses a finite \(J\).
\end{proof}

\section{Combining the period fields}\label{sec:fields}

For a class of comparison systems let its period field be the subfield
of \(\C\) generated over \(k\) by the comparison matrix entries in
rational Betti and algebraic de Rham bases. We use the following two
fields from \cite{OAI}.
\begin{itemize}
\item \(\PP\) is the period field of the pure part of the geometric
category, allowing finite direct sums of pure systems. This is
\lean{(HGeometric.purePart id).periodField}.
\item \(F_1\) is the period field of the category generated by
\(1\)-motivic realizations. The equality with the field generated
by their individual entries is \up{MixedTate/OneField}{F1_eq_adjoin}.
\end{itemize}
Set \(K=\PP\cap F_1\). We will only need membership in these fields or
algebraicity over them. No inclusion between \(\PP\) and \(F_1\) is
required.

\subsection{The common field}
We record the realization results used in the following argument.
In the geometric comparison theory of \cite{OAI}, systems of \(1\)-motives
are geometric, and the weight filtration of a geometric system is
exhaustive. A pure system is consequently in the pure part. The Tate
system is a pure \(1\)-motivic system with comparison entry \(\tate\).
The realization of an abelian variety has weight \(-1\). For a given
universal vector extension one can complete a rational Betti marking by
an algebraic de Rham basis in that same extension. Its comparison map on
rational Betti vectors gives rational periods in the extension and projects
to the marked periods on the abelian variety. The projection is bijective
on rational period lattices. We use
\up{Proofs/CommonPeriodFields}{OneGeometric.assembled},
\up{MixedTate/AV/RSpec}{RealizationGood.complete} and
\up{MixedTate/AV/ExtExp}{bijective_dQ}, with the geometric comparison
results of \cite{OAI,Mon,MT}.

\begin{lemma}\label{lem:common}
We have \(\pi\in K\). For every nonintegral rational \(x\) there exists
an integer \(m>0\) for which \(\Gamma(x)^m\in K\).
\end{lemma}

\begin{proof}
The comparison entries of every pure \(1\)-motivic system belong to
both fields by the preceding facts. Applying this to the Tate object
gives \(\tate\in K\), hence \(\pi\in K\).

Let \(w=\omega(v)\) be a CM eigenperiod for an abelian variety \(A\),
with universal vector extension \(U\to A\). Here \(v\) is a rational
period of \(U\), and \(\omega\) is an algebraic linear form on its Lie
algebra. Keep this \(U\) when choosing the frame. Let \(b_1,\ldots,b_h\)
be its algebraic de Rham basis and \(P=(P_{ij})\) the comparison
matrix. All entries of \(P\) lie in \(K\). Choose \(z\in\Q^h\) giving
the projection of \(v\) in the Betti marking of \(A\). The vector
\[
 v'=\sum_i b_i\sum_j P_{ij}z_j
\]
is a rational period of \(U\) with the same projection as \(v\). Injectivity
on rational period lattices gives \(v'=v\). Thus
\begin{equation}\label{eq:period}
 w=\sum_{i,j}\omega(b_i)P_{ij}z_j\in K,
\end{equation}
since \(\omega(b_i)\in k\). Equality of projections alone on the ambient
Lie algebras would not justify this step.

By Input~\ref{in:CM}(2), clearing denominators in the expression of
\([\Gamma(x)]\) in \(V\) gives
\[
 \Gamma(x)^m=\alpha\,\tate^{a_0}\prod_{\nu=1}^h w_\nu^{a_\nu},
 \qquad m>0,\quad a_\nu\in\Z,\quad \alpha\in k^\times ,
\]
for finitely many eigenperiods \(w_\nu\). They are nonzero, so
\eqref{eq:period} proves the assertion.
\end{proof}

\subsection{The logarithms}
Here the period theorem is used with the full pure part. We state
precisely the geometric properties needed for the calculation.
For a system \(X\), write \(\langle X\rangle\) for the tensor
subcategory it generates, including subquotients and duals, and
\(E(X)\) for its period field.

\begin{upstreamresult}[Geometric comparison and intersection]\label{in:logs}
For distinct rational primes \(p_1,\ldots,p_s\), put
\(\ell=(\log p_1,\ldots,\log p_s)\), a row vector. Write
\[
 D(a,b)=\begin{pmatrix}a&b\\0&I_s\end{pmatrix}
 \qquad (a\in\C^\times,\ b\in\C^s).
\]
The following are the geometric comparison results of \cite{OAI}
in the form we use.
\begin{enumerate}
\item The multiplicative group marked by \(1,p_1,\ldots,p_s\)
provides a geometric system \(X\), in the dual relative convention,
with matrix \(D(\tate,\ell)\). Its Hodge action has image
\(D(a,(a-1)\ell/\tate)\) for \(a\in\C^\times\). Its graded system is
a Tate line of weight \(-2\) and \(s\) trivial lines of weight zero.
\item The comparison is generic, so
\(\trdeg_k E(X)=\dim\operatorname{MT}(X)\), where
\(\operatorname{MT}(X)\) is the smallest algebraic group defined over
\(\Q\) containing the Hodge action.
\item The intersection of \(\langle X\rangle\) with the pure part is
generated by the graded system. The two period fields are linearly
disjoint over the period field of that intersection.
\end{enumerate}
\end{upstreamresult}

The frames in (1) arise from the differential \(dt/t\), the loop
around zero and paths from \(1\) to the marked points. Their integrals
are \(\tate\) and the chosen real logarithms. The needed frame and
grading identifications are
\up{MumfordTate/Example/Frames}{Choice.exists_frames},
\up{MumfordTate/Example/Shape}{system_T} and
\up{MumfordTate/Example/Graded}{isGrade}.
For (2) and (3) we use the geometric category, grading and intersection
theorems as combined in
\up{MumfordTate/Example/Independence}{Example.independent} and
\up{MumfordTate/Example/Graded}{field_result_of_category}.
Part (3) is a linear disjointness assertion. Knowing just the
intersection of the two fields would be insufficient.

\begin{lemma}\label{lem:logs}
The real logarithms of the primes are algebraically independent over
\(\PP\), and every one of them belongs to \(F_1\).
\end{lemma}

\begin{proof}
Work with a finite list as above. The numbers \(\tate,\ell_1,\ldots,\ell_s\)
are linearly independent over \(\Q\). Taking imaginary parts first
eliminates \(\tate\), and clearing denominators and exponentiating gives
a product of distinct primes to integer powers equal to \(1\).
Unique factorization eliminates the remaining coefficients.

Let \(H=\operatorname{MT}(X)\). It lies in the group of all \(D(a,b)\)
since that group is defined over \(\Q\) and contains the Hodge action.
The translation kernel
\[
 W=\{b\in\C^s:D(1,b)\in H\}
\]
is a linear subspace defined over \(\Q\). Indeed it is an algebraic
subgroup of an additive group in characteristic zero, and scalar
multiplication also follows by conjugating by the Hodge action. Put
\(v=\ell/\tate\). For \(\sigma\in\operatorname{Aut}(\C/\Q)\), both
\(D(2,\sigma v)\) and \(D(2,v)\) belong to \(H\). Their quotient gives
\(\sigma v-v\in W\). If \(W\) were proper, a nonzero rational linear
form \(f\) would annihilate it. Then \(f(v)\) would be fixed by every
such \(\sigma\) and hence rational. Here the fixed field is \(\Q\) by
extension of embeddings on algebraic numbers and freedom to move a
transcendence basis. The equation \(f(\ell)=f(v)\tate\) contradicts
linear independence. Thus \(W=\C^s\), and the Hodge action surjects on
the scaling coordinate. It follows that \(H\) has dimension \(s+1\).

The matrix generates \(E(X)=k(\tate,\ell_1,\ldots,\ell_s)\). By
Input~\ref{in:logs}(2) its generators are algebraically independent.
The graded system generates exactly \(k(\tate)\), so by
Input~\ref{in:logs}(3) the field \(E(X)\) is linearly disjoint from
\(\PP\) over \(k(\tate)\). Distinct monomials in the \(\ell_j\) are
linearly independent over \(k(\tate)\) and remain so over \(\PP\).
This proves the first assertion for every finite list.

For the second, the Kummer \(1\)-motive associated to
\(1\mapsto p\) from \(\Z\) to \(\mathbb G_m\) supplies the logarithm
of \(p\) as a comparison entry up to a multiple of \(\tate\).
Equivalently use \up{MixedTate/OneKummer}{logField_le_F1}
with the real logarithm and \(\exp(\log p)=p\).
\end{proof}

\subsection{Two numerical subfamilies of the Dirichlet theorem}

\begin{upstreamresult}[Dirichlet values over \(F_1\)]\label{in:dir}
For \(m\ge1\) let \(\chi\) run over primitive Dirichlet characters of
conductor \(m\), including the trivial character of conductor \(1\).
The family
\[
 \left(L(n,\chi)\right)_{n\ge2,\ \chi(-1)=(-1)^{n-1}},
 \qquad L(n,\chi)=\sum_{r=1}^\infty\frac{\chi(r)}{r^n},
\]
indexed by all such triples \((n,m,\chi)\), is algebraically independent
over \(F_1\).
\end{upstreamresult}
This is the \up{MixedTate/Dirichlet/Over}{DirichletOver.all} projection
of \up{Proofs/CommonPeriodFields}{DirichletOverOne.assembled}
in \cite{OAI}. The indexing and the evaluation by the actual series
are specified in \up{MixedTate/Dirichlet/Index}{DLIndex}.

\begin{lemma}\label{lem:dir}
The combined family
\((\zeta(2j+3))_{j\ge0},(\beta(2j+2))_{j\ge0}\)
is algebraically independent over \(F_1\).
\end{lemma}
\begin{proof}
For \(n=2j+3\) use the conductor-one character. It is even, and its
series is \(\zeta(n)\). For \(n=2j+2\) take the character
\(\chi_4\) which vanishes on even numbers and has
\(\chi_4(2r+1)=(-1)^r\). It is odd and primitive, since both proper
divisors of \(4\) have trivial unit groups. Its absolutely convergent
series reduces to
\[
 L(2j+2,\chi_4)=
 \sum_{r\ge0}\frac{(-1)^r}{(2r+1)^{2j+2}}=\beta(2j+2).
\]
Both assignments meet the parity requirement. Each is injective by
weight and their images are disjoint by conductor. Restriction of
Input~\ref{in:dir} along this injection proves the claim.
\end{proof}

\subsection{The field argument}
For \(D\subset\C\) a field, write \(D^{\mathrm a}\) for the elements
of \(\C\) algebraic over \(D\). We use two elementary facts. First, a
family algebraically independent over \(D\) stays independent over
\(D^{\mathrm a}\). For a finite tuple \(y\), any proposed relation has
coefficients in a finite extension \(E/D\). Both \(E/D\) and
\(E(y)/D(y)\) are algebraic, so
\(\trdeg_E E(y)=\trdeg_D D(y)\). Second, if \(b\) is independent over
\(k\) and \(y\) is independent over a field containing \(k(b)\), then
\((b,y)\) is independent over \(k\). Expand a proposed relation in
monomials in \(y\). A nonzero coefficient polynomial in \(b\) stays
nonzero after evaluation.

\begin{proof}[Proof of Theorem~\ref{thm:criterion}]
Necessity follows by restricting to \(\pi\) and the Gamma row and
applying Proposition~\ref{prop:gamma}. Conversely, suppose the matrices
have full column rank. Then \(b=(\pi,(\Gamma(x_i))_{i\in I})\) is
independent over \(k\). Let \(\ell\) denote all the prime logarithms
and \(y\) the two families of Lemma~\ref{lem:dir}. By
Lemmas~\ref{lem:common} and~\ref{lem:logs},
\[
  k(b)\subset\PP^{\mathrm a},\qquad
  k(b,\ell)\subset F_1^{\mathrm a}.
\]
The logarithms are independent over \(\PP^{\mathrm a}\), so \((b,\ell)\)
is independent over \(k\). The tuple \(y\) is independent over
\(F_1^{\mathrm a}\), so all of \((b,\ell,y)\) is independent over \(k\).
The final assertion about common denominators was proved in
Proposition~\ref{prop:gamma}.
\end{proof}

\section{Separating the centred columns}\label{sec:arithmetic}

We now work entirely with finite groups and the rational-valued columns in
\eqref{eq:column}. In this section we show the stronger linear
independence over \(\C\). In particular no selection by a preliminary
rank test is necessary.

\subsection{Projection to an exact conductor}
A character on \(U_d\) is called odd when \(\chi(-1)=-1\). Its conductor
is the least divisor of \(d\) through which it factors. Prime by prime
this is obtained by taking the smallest exponent through which the local
character factors. This description also proves that the conductor
divides every inducing modulus dividing \(d\), and does not change on
inflation to a multiple of \(d\).

\begin{lemma}\label{lem:nonzero}
For a primitive odd character \(\chi\) modulo \(d\),
\begin{equation}\label{eq:nonzero}
 B(\chi)=\sum_{u\in U_d}\chi(u) C_{1/d,d}(u)=-L(0,\chi)\ne0.
\end{equation}
\end{lemma}

\begin{proof}
Grouping the Dirichlet series by residue classes in \(\Re s>1\)
and continuing gives
\[
 L(s,\chi)=d^{-s}\sum_{a=1}^{d}\chi(a)\zeta(s,a/d).
\]
Here \(\zeta(s,x)\) denotes the Hurwitz zeta function. For clarity, the
value at zero follows by applying the trapezoidal rule on the unit
intervals to \(f_s(t)=(x+t)^{-s}\), \(x>0\). With
\[
 R_m(s)=\frac{f_s(m)+f_s(m+1)}2-\int_m^{m+1} f_s(t)\,dt,
\]
summing the identity for \(\Re s>1\) gives
\[
 \zeta(s,x)=\tfrac12 x^{-s}+\frac{x^{1-s}}{s-1}
                  +\sum_{m\ge0}R_m(s).
\]
On compact subsets of \(\Re s>-1\), the second derivative
\(s(s+1)(x+t)^{-s-2}\) bounds the errors by a summable sequence,
since the minimum real part on the compact set exceeds \(-1\).
Thus the series is locally normally convergent there. Each \(R_m(0)\)
vanishes, giving \(\zeta(0,x)=1/2-x\) and the equality in
\eqref{eq:nonzero}.

For an odd primitive character, the completed function
\[
 \Lambda(s,\chi)=(d/\pi)^{(s+1)/2}
                 \Gamma((s+1)/2)L(s,\chi)
\]
satisfies the functional equation relating
\(\Lambda(0,\chi)\) to \(\Lambda(1,\overline\chi)\) by a nonzero
root number \cite[\S25.15]{DLMF}. Both Gamma factors are finite and
nonzero. As \(\overline\chi\) is nonprincipal, Dirichlet nonvanishing
at \(1\) \cite[\S19.4]{Suth} finishes the proof.
\end{proof}

\begin{lemma}[Separation of denominators]\label{lem:project}
Let \(d\mid N\), let \(\chi\) be primitive odd modulo \(d\), and let
\(\widetilde\chi\) be its inflation to \(U_N\). Define
\[
 \mathcal L_\chi(f)=
 \frac{\sum_{u\in U_N}\widetilde\chi(u)^{-1} f(u)}
      {\sum_{u\in U_N}\widetilde\chi(u)^{-1} C_{1/d,N}(u)}.
\]
The denominator is nonzero. For \((a,e)=1\), \(e\mid N\), \(e\ge2\),
\[
 \mathcal L_\chi(C_{a/e,N})=
 \begin{cases}
  0& d\nmid e,\\
  \chi(a)& e=d.
 \end{cases}
\]
No value is asserted when \(e\) is a proper multiple of \(d\).
\end{lemma}

\begin{proof}
By equal fibre sizes, the denominator is
\(|\ker(U_N\to U_d)|B(\chi^{-1})\). If \(d\nmid e\), the character is
nontrivial on \(\ker(U_N\to U_e)\), since otherwise its conductor would
divide \(e\). Translation by an element of this kernel on which it is
nontrivial fixes the column and multiplies the numerator by a character
value different from \(1\). Thus the sum is zero. For \(e=d\)
reduce to \(U_d\) first, then replace \(u\) by \(a^{-1}u\) in the sum.
This gives the factor \(\chi(a)\).
\end{proof}

The first case applies even when neither \(d\) nor \(e\) divides the
other. This is why one can eliminate the largest denominator in the
support of a relation.

\subsection{Functions supported on pairs in each fibre}

\begin{lemma}\label{lem:fourier}
Let \(f:U_d\to\C\) be odd. Suppose that for every prime \(p\mid d\)
the sum of \(f\) over each fibre of \(U_d\to U_{d/p}\) vanishes.
Then \(f\) is a linear combination of primitive odd characters modulo \(d\).
\end{lemma}
\begin{proof}
Expand \(f\) in the character basis of \(U_d\). The coefficient of
\(\chi\) is \(|U_d|^{-1}\sum_u f(u)\chi(u)^{-1}\). Substitution
\(u\mapsto -u\) kills the even coefficients. If the conductor \(c\)
is a proper divisor of \(d\), choose \(p\mid d/c\). Then \(c\mid d/p\),
and \(\chi^{-1}\) is constant on each of the corresponding fibres.
Their zero sums kill this coefficient as well.
\end{proof}

For an oriented unit \(a\in U_d\) let \(a_q\) be its coordinate at
\(q=p^v\Vert d\). Let \(S(a)\) be the set of primes at which \(a_q\)
is a singleton. We will choose one deleted unit \(c_q\) for each \(q\).
It must agree with \(a_q\) modulo \(r=q/p\).

If \(q\) is an odd prime or \(4\), take \(c_q=-h\) modulo \(q\).
The reduction group \(U_r\) is trivial in this case. If \(r>2\), each
fibre of \(U_q\to U_r\) has \(p\) elements. Above \(t\) with
\(0<2t<r\) the deleted lift is \(t+(p-1)r\). Above \(-t\) it is the
negative of this lift. Every unit in \(U_r\) lies in exactly one of
these pairs since \(r>2\). Choose the deleted lift in the fibre of
\(a_q\). These choices satisfy
\begin{equation}\label{eq:holes}
\begin{aligned}
 &a_q\text{ a singleton}\ \Longrightarrow\ c_q=-a_q,\\
 &-c_q\text{ kept}\ \Longrightarrow\ -c_q\text{ is the singleton}.
\end{aligned}
\end{equation}
There is no local factor \(2\), since \(a\) was oriented.

Using the Chinese remainder identification \(U_d=\prod_{q\Vert d}U_q\),
where \(q\) in such products always runs over exact prime powers, put
\begin{equation}\label{eq:box}
 H_a(u)=\prod_{q\Vert d}\bigl(\ind_{u_q=a_q}-\ind_{u_q=c_q}\bigr),
 \qquad f_a(u)=H_a(u)-H_a(-u).
\end{equation}
On a fibre of \(U_d\to U_{d/p}\) all coordinates except the one at
\(q=p^v\) are fixed. In that coordinate the two indicators sum to the
same number. Thus \(H_a\) has zero fibre sums. Reflection permutes the
fibres, so \(f_a\) satisfies Lemma~\ref{lem:fourier}.

\begin{lemma}[Triangular separation]\label{lem:triangle}
For oriented \(a,b\in U_d\) one has
\[
 f_a(a)=
 \begin{cases}1&\text{if there is a paired coordinate},\\
               2&\text{if all coordinates are singletons},
 \end{cases}
 \qquad
 f_a(b)=0\quad\text{if }b\ne a,\quad |S(b)|\le |S(a)|.
\]
\end{lemma}

\begin{proof}
The only oriented unit in the support of \(H_a\) is \(a\), with value
\(1\), since each \(c_q\) is deleted. In a paired coordinate,
\(-a_q\) is kept and differs from \(a_q\), so \(H_a(-a)=0\) if any
pair occurs. Otherwise \(H_a(-a)=(-1)^{|S(a)|}=-1\) by the orientation
rule.

Suppose \(H_a(-b)\ne0\). At a singleton of \(a\), the alternative
\(-b_q=a_q\) would make \(b_q=c_q\), which is impossible. Therefore
\(-b_q=c_q\), so \(b_q=a_q\). In particular \(S(a)\subseteq S(b)\).
Under the cardinality hypothesis they coincide. At every remaining
coordinate \(-b_q=c_q\) is impossible by \eqref{eq:holes}, because
\(b_q\) is kept and paired. Hence \(b_q=-a_q\) at every paired
coordinate. If there is one, the first such coordinate cannot be
positive for both. If there is none, all coordinates already agree.
This proves the assertion.
\end{proof}

\begin{proof}[Proof of Theorem~\ref{thm:main}]
Suppose there is a nontrivial relation among finitely many columns
\(C_{x,N}\), \(x\in\B[N]\). Replace each reflected representative by its
oriented one, changing the coefficient's sign where necessary, since
\(C_{1-x,N}=-C_{x,N}\). We obtain
\begin{equation}\label{eq:rel}
 \sum_e\ \sum_{b\ {\rm oriented\ mod}\ e}
       t_{e,b}\,C_{b/e,N}=0 .
\end{equation}
Choose the largest \(d\) occurring with a nonzero coefficient, then
\(a\) with \(t_{d,a}\ne0\) and \(|S(a)|\) maximal among those terms.
For every primitive odd character \(\chi\) of conductor \(d\),
Lemma~\ref{lem:project} gives
\[
 \sum_b t_{d,b}\chi(b)=0 .
\]
By Lemma~\ref{lem:fourier} and \eqref{eq:box}, the same identity holds
with \(f_a\) in place of \(\chi\). Lemma~\ref{lem:triangle} leaves
\(t_{d,a}f_a(a)=0\), a contradiction. Thus all finite column tests pass.
Theorem~\ref{thm:criterion} now proves the asserted independence.
\end{proof}

\subsection{The exact number of arguments}

\begin{proposition}\label{prop:count}
For every \(N>2\), the columns indexed by \(\B[N]\) are a basis of the
odd functions \(U_N\to\Q\), and \(|\B[N]|=\varphi(N)/2\).
The number \(|\B_d|\) equals the number of primitive odd characters
of conductor \(d\).
\end{proposition}
\begin{proof}
At each \(q=p^v\) take the vector space on symbols \(e_b\), \(b\in U_q\),
over \(\C\), and quotient by the sums of the basis vectors in the
fibres over \(U_{q/p}\). In the character decomposition this removes
exactly the characters inflated from \(q/p\), so the remaining characters
are the primitive ones. For \(q=2\) the quotient is zero. Otherwise
deleting one slot in each fibre gives a basis. In the case of
\eqref{eq:positive} this basis consists of pairs interchanged by
reflection \(c:e_b\mapsto e_{-b}\). At an odd prime or at \(4\), replace
\(e_h\) by \(t_q=\sum_{b=1}^h e_b\). The full fibre sum is zero, so
\(ct_q=-t_q\). The other basis vectors form interchanged pairs.

The tensor product over \(q\Vert d\) has exactly the characters of
conductor \(d\), each once. The dimension of its odd part counts the
oriented units. Indeed, a basis tensor with at least one paired
coordinate is exchanged up to sign with another one. Each such orbit
contributes one odd direction, represented by the first positive choice.
The tensor of singletons, if present, is odd precisely when their number
is odd. This is the rule of Definition~\ref{def:table}. Summing over
\(d\mid N\) counts every odd character of \(U_N\) once, by its conductor.
For \(N>2\) the involution \(u\mapsto-u\) has no fixed points, so this
number is \(\varphi(N)/2\). The columns are rational, odd and independent
by the proof of Theorem~\ref{thm:main}, giving the claimed rational basis.
\end{proof}

\section{An integral refinement and the generated field}\label{sec:integral}

This section gives additional mathematical consequences. The Lean
audit in Section~\ref{sec:lean} covers the joint theorem and the matrix
criterion. It does not certify the integral calculation below.

A rational basis would suffice to deduce that the other Gamma values
are algebraic over the field generated by the family. To determine
the extension itself, we need integral exponents. We give the argument
for the actual representatives of Definition~\ref{def:table}.

\subsection{The distribution lattice}
Fix \(N\ge1\). Let \(P_N\) be the free abelian group on symbols
\(E_x\) with \(0<x<1\) and \(Nx\in\Z\). Let \(C:P_N\to\Q^{U_N}\)
send \(E_x\) to \(C_{x,N}\). Let \(D_N\) be generated by
\begin{equation}\label{eq:dist}
 E_x+E_{1-x},\qquad
 \sum_{j=0}^{p-1} E_{(x+j)/p}-E_x
\end{equation}
for primes \(p\) whenever all indices belong to \(P_N\).
Then \(D_N\subseteq\ker C\). For the second relation \(u\in U_N\)
is prime to \(p\), so multiplication by \(u\) permutes the shifts
modulo \(p\), and summing the fractional parts gives
\(\{ux\}+(p-1)/2\).

\begin{theorem}[Integral reduction]\label{thm:lattice}
For every \(N\),
\begin{equation}\label{eq:int}
 C(P_N)=\bigoplus_{y\in\B[N]}\Z C_{y,N},
 \qquad 2\ker C\subseteq D_N .
\end{equation}
\end{theorem}

\begin{proof}
We work in \(P_N/D_N\) in order of decreasing exact denominator.
The issue is a possible element of order two in a successive quotient.
We construct a lift killed by two before passing down to the next level.

\smallskip\noindent
\emph{Step 1. Local bases modulo lower denominators.}
For \(d\mid N\), \(d>2\), denote the generator \(E_{a/d}\) for
\(a\in U_d\) by \(e_{d,a}\). Modulo terms of proper divisor denominator,
the sum over each fibre of \(U_d\to U_{d/p}\) vanishes by
\eqref{eq:dist}. In fact, lifting \(a/(d/p)\) gives the numerators
\(a+j(d/p)\), and the nonunits among these reduce to smaller
denominators. The upper layer is thus a quotient of
\begin{equation}\label{eq:tensor}
 \bigotimes_{q=p^v\Vert d}
 \left(\Z[U_q]\Big/\Big\langle
  \sum_{b\mapsto t} e_b : t\in U_{q/p}\Big\rangle\right)
\end{equation}
with the further rule \(1+c=0\), where \(c\) negates every
coordinate simultaneously. Here \(\Z[U_q]\) denotes the free group
on the local symbols. The surjection follows by inserting local basis
symbols using the Chinese remainder theorem.

The local bases in Proposition~\ref{prop:count} work integrally.
Deleting one entry per fibre has determinant of absolute value one
in the quotient presentation, and replacing \(e_h\) by \(t_q\) is
unitriangular. Any tensor with at least one paired coordinate can be
oriented using \(c\) and a sign. The all-\(t_q\) tensor, when it exists,
is kept for an odd number of factors. For an even number of factors
only its double is known to vanish in the upper layer. We address
that case next.

\smallskip\noindent
\emph{Step 2. Lifting the exceptional tensor.}
Suppose the local factors belong to an ordered set
\(S=(q_1,\ldots,q_s)\) of distinct odd primes and possibly \(4\), with
different underlying primes. Put \(d_A=\prod_{q\in A}q\) for \(A\subseteq S\).
Work for the moment in the direct sum of the free groups on \(U_{d_A}\).
For \(A=\varnothing\) use a dummy generator \(e_0\) fixed by \(c\).
Send this summand to zero when mapping to \(P_N\).

For \(q\notin A\) let \(p\) be its underlying prime. Define \(S_q\)
to insert the sum over all units at \(q\), retaining the old coordinates,
and \(F_q\) to multiply the old numerator by \(p^{-1}\) modulo \(d_A\),
fixing \(e_0\). Write
\[
  D_q=S_q+F_q-1 .
\]
Its image maps into \(D_N\). Indeed, for an odd prime \(q=p\) and a
nonempty old level, among the \(p\) lifts the one divisible by \(p\)
gives \(F_q\), and the other lifts give \(S_q\). At \(q=4\) first
double the denominator of the old fraction. The even lift gives
\(F_q\) and the odd lift has denominator \(2d_A\). Doubling the latter
once more gives both unit lifts at \(4\). Adding these two relations
gives \(D_q\). At the empty level the full unit sum is a sum of
reflection pairs. The operators for distinct new coordinates commute
on the levels where both apply. Indeed multiplication by the inverse
of one prime permutes the full sum at the other coordinate. Each
operator also commutes with \(c\).

We construct \(z_S\), supported on levels \(A\subseteq S\), starting
with \(z_\varnothing=e_0\), such that
\begin{equation}\label{eq:rec}
 (1-(-1)^s c)z_S
  =\sum_{j=1}^s(-1)^{j-1}D_{q_j}z_{S\setminus\{q_j\}}=:R_S.
\end{equation}
The removed-coordinate order is inherited. For \(s>0\), the right
side has no empty component. Moreover
\((1+(-1)^s c)R_S=0\). To see this, substitute the recursion on
each smaller set. Terms with two distinct removed indices cancel in
opposite orders by commutativity. For \(s=1\) use \((1-c)e_0=0\).
On each nonempty level reflection acts freely in pairs. On each pair
the kernel of \(1+(-1)^s c\) is integrally the image of \(1-(-1)^s c\),
since a pair of coefficients in the kernel has the form
\((a,-(-1)^s a)\). This solves \eqref{eq:rec} integrally.

One may prescribe the top component to be
\begin{equation}\label{eq:top}
 T_S=\bigotimes_{j=1}^s c^{\,s-j}t_{q_j}
\end{equation}
in the \emph{free} layer. In fact only \(S_{q_j}\) contributes to the
top component of the \(j\)-th term of \(R_S\). It inserts
\(t_{q_j}+ct_{q_j}\). On the earlier factors the exponents in
\eqref{eq:top} decrease by one, and on the later factors they stay
unchanged. If \(T^{(j)}\) is \(T_S\) reflected in its first \(j\)
coordinates, the unsigned top contribution is therefore
\(T^{(j-1)}+T^{(j)}\). The alternating sum telescopes to
\(T_S-(-1)^s cT_S\), as required.

For even \(s>0\), \eqref{eq:rec} gives \(2z_S\in D_N\) after projection
to \(P_N\), since \(1+c\) already vanishes modulo reflection.
In \eqref{eq:tensor}, \(T_S\) equals the all-\(t_q\) tensor up to
sign. Consequently the latter can be reduced to lower levels plus an
element killed by two in \(P_N/D_N\). This lifting step prevents powers
of two from accumulating in successive eliminations.

\smallskip\noindent
\emph{Step 3. Returning to the chosen coordinates.}
For all retained tensors, expand each \(t_q=e_h+\sum_{b<h}e_b\).
The leading term is the desired tensor of actual residues. Every
other term has fewer singleton factors and can be reoriented by
reflection. Equivalently, expand \(e_h=t_q-\sum_{b<h}e_b\) in the
quotient bases of Step~1. Reorientation in those bases takes a sign
and preserves the number of \(t_q\) factors. Thus the transition is
triangular over \(\Z\) with diagonal entries \(1\) up to orientation
signs. Replacing an oriented fraction by its reflected representative
also takes only a sign. At \(d=2\), \(2E_{1/2}\) is a reflection
relation.

It follows by descending through the divisors that for any \(v\in P_N\)
there are integers \(m_y\) with
\[
 2\Big(v-\sum_{y\in\B[N]}m_y E_y\Big)\in D_N .
\]
Applying \(C\) gives integral generation, since its target is
torsion-free. The column independence already proved gives uniqueness.
When \(C(v)=0\) every \(m_y\) is zero, proving both claims.
\end{proof}

\subsection{From exponents to the actual field}
Let
\[
 F=k\bigl(\A(\B)\bigr),\qquad
 F_{\rm all}=F\bigl(\Gamma(x):x\in\Q_{>0}\bigr).
\]

\begin{corollary}\label{cor:field}
For \(0<x<1\), \(Nx\in\Z\), write \(C_{x,N}=\sum_y m_y C_{y,N}\)
in the basis of Theorem~\ref{thm:lattice}. Then
\begin{equation}\label{eq:mult}
 \Gamma(x)=\alpha_x\,\pi^{(1-\sum_y m_y)/2}
           \prod_{y\in\B[N]}\Gamma(y)^{m_y},
 \qquad \alpha_x\in k\cap\mathbb R_{>0}.
\end{equation}
In particular \(F_{\rm all}=F(\sqrt\pi)\) and
\([F_{\rm all}:F]=2\). Replacing \(\pi\) by \(\sqrt\pi\) in
\(\A(\B)\) gives algebraically independent generators of \(F_{\rm all}\).
\end{corollary}

\begin{proof}
Map \(E_x\) to \([\Gamma(x)/\sqrt\pi]\in M\). Both relations
\eqref{eq:dist} vanish under this map. The reflection formula gives
the factor \(1/\sin(\pi x)\), algebraic for rational \(x\) by roots
of unity. Gauss multiplication gives the factor
\(2^{(p-1)/2}p^{1/2-x}\) after normalization
\cite[\S5.5]{DLMF}. Since \(M\) is torsion-free,
Theorem~\ref{thm:lattice} kills the whole kernel of \(C\).
Rearranging gives \eqref{eq:mult}, with a positive factor since all
values and the chosen square root are positive.

The recurrence \(\Gamma(x+1)=x\Gamma(x)\) and the factorial values
handle all other positive rationals. This proves one field inclusion.
The reverse follows from \(\Gamma(1/2)=\sqrt\pi\). By
Theorem~\ref{thm:main}, \(F\) is a rational function field in \(\pi\)
over the field generated by the other entries and \(k\).
The order at \(\pi=0\) of any square is even, whereas that of \(\pi\)
is one. Thus \(X^2-\pi\) is irreducible over \(F\). The square root is
transcendental over the field generated by the other entries, because
its square is. This proves the last assertion.
\end{proof}

\begin{example}[A missing denominator]\label{ex:12}
At level \(12\) the rows \(u=1,5\) determine all odd columns by
reflection. Direct substitution gives
\[
 \begin{array}{c|rrrr}
    &C_{1/3,12}&C_{1/4,12}&C_{1/12,12}&C_{5/12,12}\\ \hline
  1 &-1/6&-1/4&-5/12&-1/12\\
  5 & 1/6&-1/4&-1/12&-5/12
 \end{array}
\]
The last two columns are respectively the sum of the first two and
the second minus the first. Formula~\eqref{eq:mult} therefore gives
\[
 \Gamma(1/12)=\alpha\,\frac{\Gamma(1/3)\Gamma(1/4)}{\sqrt\pi},
 \qquad
 \Gamma(5/12)=\alpha'\,\frac{\sqrt\pi\,\Gamma(1/4)}{\Gamma(1/3)}
\]
for positive algebraic \(\alpha,\alpha'\). We can identify the
obstruction explicitly. With \(A=\Gamma(1/12)\), \(B=\Gamma(5/12)\),
triplication at \(1/12\) and reflection at \(1/4\) give
\(AB=\sqrt2\,3^{1/4}\Gamma(1/4)^2\). Duplication at \(1/6\) and
reflection at \(1/3\) give
\(\Gamma(1/6)=2^{-1/3}\sqrt3\,\Gamma(1/3)^2/\sqrt\pi\).
Duplication at \(1/12\), followed by reflection at \(5/12\), now yields
\(A/B=2^{5/6}\sin(5\pi/12)\Gamma(1/6)/\sqrt\pi\). Multiplying gives
\[
 \pi\,\Gamma(1/12)^2=
 2\cdot3^{3/4}\sin(5\pi/12)\,\Gamma(1/3)^2\Gamma(1/4)^2 .
\]
\end{example}

\section{Formal verification and scope}\label{sec:lean}

The formal development is available at the fixed revision of
\emph{FourRows-Lean} cited in \cite{Lean}. Its main declaration
\modulelink{FourRows}{FourRows.joint_independence} has no additional
mathematical hypotheses. Inside \(\C\), the coefficient type is
\lean{algebraicClosure} applied to \(\Q\) and \(\C\). The indexing type
has the form
\begin{equation*}
  (\N\sqcup\N)\ \sqcup\
  \bigl(\{\text{primes}\}\sqcup(\{\ast\}\sqcup\B)\bigr).
\end{equation*}
The two copies of \(\N\) start at zero. The special point \(\ast\)
maps to \(\pi\). The formal beta term is the defining infinite sum.
The Gamma subtype is \modulelink{FourRows/Selected}{CRT.Offered}.
In particular, a test of linear independence does not occur in the
index of the main theorem.

\begin{table}[htbp]
\centering
\small
\caption{Correspondence with the formal development. Links point to the
files at the cited revision. Names are relative to \lean{FourRows}.}
\label{tab:lean}
\begin{tabular}{@{}ll@{}}
\toprule
Mathematical statement & Lean declaration\\
\midrule
Definition~\ref{def:table} & \modulelink{FourRows/Table}{CRT.oriented}, \modulelink{FourRows/Table}{CRT.offered}\\
Proposition~\ref{prop:gamma} & \modulelink{FourRows/Gamma}{piGamma_ai_iff_centered}\\
Lemma~\ref{lem:common} & \modulelink{FourRows/Periods}{pi_pureOne}, \modulelink{FourRows/Periods}{gamma_power_mem}\\
Lemma~\ref{lem:logs} & \modulelink{FourRows/Logs}{primeLogs_pure}, \modulelink{FourRows/Dirichlet}{primeLogs_F1}\\
Input~\ref{in:dir} and Lemma~\ref{lem:dir} & \modulelink{FourRows/Dirichlet}{dirichlet_F1}, \modulelink{FourRows/Dirichlet}{zeta_beta_F1}\\
Theorem~\ref{thm:criterion} & \modulelink{FourRows/Joint}{joint_iff_finite_matrices}\\
Lemma~\ref{lem:nonzero} & \modulelink{FourRows/Nonvanishing}{primitive_odd_sum_ne_zero}\\
Lemmas~\ref{lem:project} and~\ref{lem:fourier} & \modulelink{FourRows/Projection}{CRT.exists_projection_direct}, \modulelink{FourRows/Fourier}{mem_span_primitive_odd}\\
Lemma~\ref{lem:triangle} and elimination & \modulelink{FourRows/Separation}{CRT.reflection_triangular}, \modulelink{FourRows/Full}{CRT.isolate}\\
Independence of the table & \modulelink{FourRows/Full}{CRT.original_independent}\\
Theorem~\ref{thm:main} & \modulelink{FourRows}{joint_independence}\\
Polynomial formulation & \modulelink{FourRows}{no_polynomial_relation}\\
\bottomrule
\end{tabular}
\end{table}

The formal argument uses rational columns on the cyclotomic Galois
group. In the separation step it can take \(N=d!\) for the largest
denominator \(d\), since every smaller denominator divides \(d!\).
The auxiliary selection predicate tests independence from earlier
columns. The proof of \modulelink{FourRows/Full}{CRT.all_pass} shows
that every offered point passes. The terminal theorem therefore applies
to the entire arithmetic table. The complex linear independence
argument in Section~\ref{sec:arithmetic} implies the rational statement
needed in Lean. The count in Proposition~\ref{prop:count} and the
integral and field refinements in Section~\ref{sec:integral} are
paper proofs.

\subsection*{Reproduction}
With Git, Python and Elan installed, check out the revision in
\cite{Lean}. From the repository root run the two commands below.
\begin{verbatim}
    python prepare.py --mathlib-cache
    python verify.py
\end{verbatim}
The repository fixes Lean~4.34.1 and the Mathlib revision in its manifest. It includes the original Git blobs of
the 4,054 upstream Lean modules used by the preparation script. The
default build uses 4,044 of them byte for byte. Three unused declarations
are omitted in two modules and proofs or comparisons in eight further
modules are reorganized to reduce memory use. The
\href{\repo/blob/\revision/vendor/README.md}{source record}
identifies the changes and hashes. No omitted declaration is made
available as an axiom.

The \href{\repo/blob/\revision/verification.txt}{verification record}
reports a build of all 23 local library modules using cached dependencies.
The \modulelink{Audit}{audit} prints the types of the two main results
and the polynomial consequence, and checks thirteen axiom lists.
Each contains only \lean{propext}, \lean{Classical.choice} and
\lean{Quot.sound}. These reports concern the stated Lean declarations in
the indicated build. They are distinct from a separate kernel replay
or a verification of every argument in the cited manuscripts.

\subsection*{Use of AI}
OpenAI's Codex was used extensively to develop and check Lean proofs,
work through the mathematical arguments, review sources and draft this
manuscript.

\end{document}